\documentclass[11pt]{article}

\usepackage[margin=1in]{geometry}
\usepackage[T1]{fontenc}
\usepackage{amsmath,amssymb,amsthm}
\usepackage{xcolor}
\usepackage{microtype}
\usepackage[most]{tcolorbox}
\usepackage[mono,sfdefault]{notomath}
\usepackage{titlesec}
\usepackage[hidelinks]{hyperref}

\hypersetup{
  pdfauthor={Alex Koutsoutis and Joseph Koutsoutis},
  pdftitle={Weak and strong edge weightings of hypergraphs and the list 1-2-3 conjecture via Saxton's permanent conjecture}
}

\titleformat*{\section}{\normalfont\rmfamily\Large\bfseries}
\titleformat*{\subsection}{\normalfont\rmfamily\large\bfseries}
\titleformat*{\subsubsection}{\normalfont\rmfamily\normalsize\bfseries}

\definecolor{myred}{RGB}{215, 0, 21}
\definecolor{mygreen}{RGB}{36, 138, 61}
\definecolor{myblue}{RGB}{0, 64, 221}
\definecolor{myyellow}{RGB}{178, 80, 0}
\definecolor{mycyan}{RGB}{0, 113, 164}
\definecolor{myindigo}{RGB}{54, 52, 163}
\definecolor{myorange}{RGB}{201, 52, 0}
\definecolor{mypink}{RGB}{211, 15, 69}
\definecolor{mypurple}{RGB}{137, 68, 171}
\definecolor{myteal}{RGB}{0, 130, 153}
\definecolor{mygray}{RGB}{108, 108, 112}

\newcommand{\bfemph}[1]{\emph{\textbf{#1}}}

\newtheorem{theorem}{Theorem}[section]
\newtheorem*{inputthm}{Permanent criterion}
\newtheorem*{corollary}{Corollary}
\newtheorem{lemma}[theorem]{Lemma}

\theoremstyle{remark}

\theoremstyle{plain}

\tcbset{
  result/.style={enhanced jigsaw,
    colframe=mycyan,interior hidden,
    before skip=9pt,after skip=9pt,
    parbox=false},
}
\tcolorboxenvironment{theorem}{result}
\tcolorboxenvironment{inputthm}{result}
\tcolorboxenvironment{corollary}{result}
\tcolorboxenvironment{lemma}{result}
\tcolorboxenvironment{conjecture}{result,colframe=mygray}
\tcolorboxenvironment{proof}{%
  blanker,breakable,left=5mm,
  before skip=9pt,after skip=9pt,
  borderline west={1mm}{0pt}{myred},parbox=false}

\newcommand{\HH}{\mathcal{H}}
\newcommand{\NN}{\mathcal{N}}
\newcommand{\R}{\mathbb{R}}
\newcommand{\per}{\operatorname{per}}

\title{\rmfamily Weak and strong edge weightings of hypergraphs and the list 1-2-3 conjecture via Saxton's permanent conjecture}
\author{
  Alex Koutsoutis\\\texttt{akoutsoutis@tamu.edu}
  \and
  Joseph Koutsoutis\\\texttt{jsk245@scarletmail.rutgers.edu}
}
\date{}

\begin{document}
\raggedbottom

\maketitle

\begin{abstract}
\setlength{\listparindent}{0pt}
\noindent
We use the recent resolution of Saxton's permanent conjecture to prove list versions of two conjectures of Bennett, Dudek, Frieze and Helenius.
Color each vertex of an \(r\)-uniform hypergraph by the sum of its incident edge weights.
If there are no isolated edges, lists of three positive real numbers per edge suffice to avoid monochromatic edges.
For arbitrary real lists, \(r\) choices suffice when \(r\geq3\), but three can fail for every \(r\geq4\), and asymptotically, some \(r\)-uniform hypergraphs require lists of size \(\Omega(r^{1/4})\).
If no two adjacent vertices belong to exactly the same edges, lists of \(r^{2}-r+1\) real numbers suffice to make every edge rainbow.
This bound is sharp whenever a projective plane of order \(r-1\) exists.
For \(r=2\), the strong weighting bound gives the list 1-2-3 conjecture.
We also obtain additive colorings of graphs from real lists of size \(d(v)+1\) at each vertex \(v\).
\end{abstract}

\section{Introduction}

We identify a hypergraph \(\HH\) with its edge set.
Give each \(f\in\HH\) a weight \(y_{f}\) from a list \(L_{f}\).
The color of a vertex \(v\) is the sum \(S_{y}(v)=\sum_{f\ni v}y_{f}\).
A weighting is \bfemph{weak} if no edge is monochromatic and \bfemph{strong} if every edge is rainbow, meaning its vertices have pairwise distinct colors.
The two requirements coincide for graphs.

All graphs and hypergraphs are finite and simple, with edges of size at least two.
An \bfemph{isolated edge} meets no other edge.
Two vertices are \bfemph{adjacent} if they lie in a common edge and \bfemph{twins} if they belong to exactly the same edges.
An isolated edge is always monochromatic, and twins always have the same color.

\begin{theorem}\label{uniform}
Let \(\HH\) be an \(r\)-uniform hypergraph, where \(r\geq2\).
\begin{enumerate}
\item\label{weakpos} If \(\HH\) has no isolated edge, it admits a weak weighting from any lists of three positive real numbers on the edges.
\item\label{stronguni} If no adjacent vertices are twins, \(\HH\) admits a strong weighting from any lists of \(r^{2}-r+1\) real numbers on the edges.
\end{enumerate}
\end{theorem}

Kalkowski, Karo\'nski and Pfender~\cite{KKP17} proved that the common palette \(\{1,\ldots,\max\{5,r+1\}\}\) suffices for a weak weighting of an \(r\)-uniform hypergraph without isolated edges.
They conjectured that \(\{1,2,3\}\) suffices for \(r=3\).
Bennett, Dudek, Frieze and Helenius~\cite[Conjecture~6]{BDFH16} extended this conjecture to all \(r\geq3\).
Part~\ref{weakpos} proves the positive list version.

For strong weightings, Bennett et al.~\cite[Conjecture~5]{BDFH16} asked for a bound depending only on \(r\) for hypergraphs without twins.
Part~\ref{stronguni} matches their projective-plane lower bound whenever \(r-1\) is a prime power.
Their lower bound of \(r^{2}-o(r^{2})\) for all large \(r\) also shows that part~\ref{stronguni} is asymptotically sharp.

In a graph, adjacent vertices are twins exactly when they form an isolated edge.
Taking \(r=2\) in Theorem~\ref{uniform}(\ref{stronguni}) therefore gives the following corollary.

\begin{corollary}[List 1-2-3 conjecture]
Let \(G\) be a graph without isolated edges and give each edge \(e\) a list \(L_{e}\) of three real numbers.
We can choose \(y_{e}\in L_{e}\) for every edge so that \(S_{y}(u)\neq S_{y}(v)\) whenever \(uv\in E(G)\).
\end{corollary}

Bartnicki, Grytczuk and Niwczyk~\cite[Conjecture~1]{BGN09} proposed this list version of the 1-2-3 conjecture of Karo\'nski, \L uczak and Thomason~\cite{KLT04}.
Keusch~\cite{Keu24} proved the original conjecture, in which every edge has the list \(\{1,2,3\}\).

Anholcer, Bosek and Grytczuk~\cite[Conjecture~4.2]{ABG19} conjectured that the statement of Theorem~\ref{uniform}(\ref{weakpos}) extends to lists of arbitrary real numbers and not just positive real numbers.
Indeed, this holds for \(r=3\) but already fails for \(r=4\).

\begin{theorem}\label{signed}
For \(r\geq3\), every \(r\)-uniform hypergraph without isolated edges admits a weak weighting from arbitrary lists of \(r\) real numbers per edge.
For every \(r\geq4\), three choices per edge can fail.
As \(r\to\infty\), the worst case requires \(\Omega(r^{1/4})\) choices per edge, even when every list excludes zero.
\end{theorem}

We first apply Saxton's permanent criterion to additive colorings of graphs by counting vertex weights (Section~\ref{sec:additive}).
For hypergraphs, we count the edge weights involved in what we will call a \emph{critical} family of coloring conditions.
Such a family is infeasible, but removing any one condition makes it feasible.
This gives Theorem~\ref{uniform} and its nonuniform extensions in Section~\ref{sec:hypergraphs}.
Section~\ref{sec:arbitrary} proves Theorem~\ref{signed}.

\section{A permanent criterion for list colorings}\label{sec:lists}

For \(1\leq j\leq\ell\), choose a weight \(x_{j}\) from a nonempty finite list \(A_{j}\subseteq\R\).
Each coloring condition will follow from an inequality \(F_{i}(x)\neq c_{i}\), where \(F_{i}\) is a real linear form and \(c_{i}\in\R\).
Following Bartnicki, Grytczuk and Niwczyk~\cite{BGN09}, we combine the inequalities into one polynomial \(Q\) and consider its degree-\(m\) part \(P\).
\begin{equation*}
    Q(x)=\prod_{i=1}^{m}\bigl(F_{i}(x)-c_{i}\bigr),\qquad P(x)=\prod_{i=1}^{m}F_{i}(x)\text{.}
\end{equation*}
We want to choose the weights so that \(Q(x)\neq0\).
By Alon's Combinatorial Nullstellensatz~\cite{Alo99}, it suffices to find a monomial \(\prod_{j}x_{j}^{t_{j}}\) in \(P\) with nonzero coefficient and \(t_{j}\leq|A_{j}|-1\) for every \(j\).

Expanding \(P\) amounts to picking one variable from each factor.
Different choices can give the same monomial, and their contributions can cancel.
The permanent keeps track of this sum.
Write \(F_{i}(x)=\sum_{j}C_{ij}x_{j}\).
For nonnegative integers \(t_{j}\) summing to \(m\), form \(M\) by taking \(t_{j}\) copies of column \(j\) of \(C\).
Then
\begin{equation}\label{eq:per}
    \per M=\left(\prod_{j=1}^{\ell}t_{j}!\right)[x_{1}^{t_{1}}\cdots x_{\ell}^{t_{\ell}}]P\text{,}
\end{equation}
where \([x_{1}^{t_{1}}\cdots x_{\ell}^{t_{\ell}}]P\) denotes the coefficient of \(x_{1}^{t_{1}}\cdots x_{\ell}^{t_{\ell}}\) in \(P\).
The factorials account for the permutations of identical copies.
Thus we seek a square matrix of nonzero permanent using at most \(|A_{j}|-1\) copies of each column \(j\).

Wu and Yang~\cite[Theorem~5.1]{WY26} recently proved the weighted permanent conjecture of Yu~\cite[Conjecture~L7.3]{Yu26}.
We use only the following special case~\cite[Theorem~5.2]{WY26}, originally conjectured by Saxton~\cite{Sax13}.

\begin{inputthm}
Let \(C\) be a real matrix with \(m\geq1\) rows.
If every set of \(k\geq1\) rows meets at least \(2k-1\) columns in nonzero entries, then some \(m\) columns form a square matrix with nonzero permanent.
\end{inputthm}

We remark that if every \(k\) rows meet at least \(k\) columns, then Hall's theorem gives a nonzero term in some permanent.
The stronger bound \(2k-1\) guarantees that at least one permanent survives cancellation.

To apply this to lists, give each variable one column for every time we may use it in the monomial.

\begin{lemma}\label{lists}
Let \(F_{1},\ldots,F_{m}\) be real linear forms in \(x_{1},\ldots,x_{\ell}\), with \(m\geq1\).
Give each variable \(x_{j}\) a nonempty finite list \(A_{j}\) of real numbers and write \(b_{j}=|A_{j}|-1\).
For \(I\subseteq[m]\), let \(U(I)\) index the variables appearing in at least one form \(F_{i}\) with \(i\in I\).

Suppose that
\begin{equation}\label{count}
    \sum_{j\in U(I)}b_{j}\geq2|I|-1
\end{equation}
for every nonempty \(I\).
Then \(\prod_{i}F_{i}(x)\) has a monomial with nonzero coefficient whose exponent in \(x_{j}\) is at most \(b_{j}\) for every \(j\).
Consequently, for any constants \(c_{i}\in\R\), there exist choices \(x_{j}\in A_{j}\) satisfying \(F_{i}(x)\neq c_{i}\) for every \(i\).
\end{lemma}

\begin{proof}
Make \(b_{j}\) copies of column \(j\) of the coefficient matrix.
The rows indexed by \(I\) now meet exactly \(b(U(I))\) columns, where \(b(U)=\sum_{j\in U}b_{j}\).
By \eqref{count}, the permanent criterion yields a square matrix with nonzero permanent.
The coefficient identity above and the Combinatorial Nullstellensatz give the desired conclusion.
\end{proof}

Anholcer et al.~\cite[Section~4]{ABG+26}, following an observation of Grytczuk, reduced the list 1-2-3 conjecture to their Conjecture~4 on hypergraph polynomials.
Its real case follows from Lemma~\ref{lists}.

\subsection{An application to additive colorings}\label{sec:additive}

In an additive coloring, each vertex receives a weight and its color is the sum of the weights of its neighbors.
Czerwi\'nski, Grytczuk and \.Zelazny~\cite{CGZ09} introduced these colorings under the name \bfemph{lucky labelings}.
For maximum degree \(\Delta\geq2\), Akbari et al.~\cite{AGMZ13} proved that lists of \(\Delta^{2}-\Delta+1\) positive integers suffice.
Koutsoutis and Koutsoutis~\cite{KK26} gave a polynomial-time algorithm for lists of \(d(v)+1\) consecutive positive integers at \(v\).
Our proof for arbitrary real lists is nonconstructive.

\begin{theorem}\label{vertex}
Orient the edges of a graph \(G\) arbitrarily and fix \(c_{uv}\in\R\) for each oriented edge \(uv\).
Give each vertex \(v\) a list \(A_{v}\subseteq\R\) of size \(d(v)+1\).
There are choices \(x_{v}\in A_{v}\) such that
\begin{equation*}
    T_{x}(u)-T_{x}(v)\neq c_{uv}\quad(uv\in E(G)),\qquad
    T_{x}(v)=\sum_{w\in N(v)}x_{w}\text{.}
\end{equation*}
\end{theorem}

Common neighbors cancel from \(T_{x}(u)-T_{x}(v)\), but each endpoint sees the weight of the other.
Counting just the endpoints suffices.
Bartnicki et al.~\cite[Theorem~3]{BBC14} used these variables for bipartite graphs.

\begin{proof}[Proof of Theorem~\ref{vertex}]
We may assume \(G\) is connected and contains edges.
For \(uv\in E(G)\), the coefficients of \(x_{u}\) and \(x_{v}\) in \(T_{x}(u)-T_{x}(v)\) are \(-1\) and \(1\), respectively.
Hence \(U(I)\) contains the set \(V(I)\) of endpoints of \(I\).
Therefore
\begin{equation*}
    \sum_{v\in U(I)}b_{v}\geq\sum_{v\in V(I)}d(v)\geq2|I|\text{.}
\end{equation*}
Lemma~\ref{lists} now applies.
\end{proof}

Taking \(c_{uv}=0\) gives the bound \(\Delta+1\) on the lucky choice number, the least common list size guaranteeing an additive coloring.
This is tight by considering \(K_{\Delta+1}\).

\section{Hypergraph edge weightings}\label{sec:hypergraphs}

\subsection{Critical families of conditions}

The condition in Lemma~\ref{lists} can fail when several edges impose the same restriction.
For example, give the three edges of a path weights \(x_{1},x_{2},x_{3}\) in order.
The resulting vertex colors are
\begin{equation*}
    x_{1},\qquad x_{1}+x_{2},\qquad x_{2}+x_{3},\qquad x_{3}\text{.}
\end{equation*}
Thus the three edges impose the conditions
\begin{equation*}
    x_{2}\neq0,\qquad x_{1}\neq x_{3},\qquad x_{2}\neq0\text{.}
\end{equation*}
With lists of size three, the two end edges together violate \eqref{count}, since they involve only one variable and \(3-1<2\cdot2-1\).
However, discarding either of these identical conditions allows us to apply Lemma~\ref{lists}.

Call a family of conditions \bfemph{infeasible} if no choice from the lists satisfies all its conditions.
We call it \bfemph{critical} if it is infeasible but every proper subfamily is feasible.
Every infeasible family contains a critical subfamily, so it suffices to rule out critical families.

In the proofs that follow, we first fix a critical family of conditions and then choose linear inequalities that are easier to work with and guarantee the corresponding conditions, without requiring the converse.
For example, to ensure that an edge is nonmonochromatic, we may require that the color of a specified vertex differ from the average color on the edge.

Formally, suppose each condition \(i\in I\) depends only on the variables indexed by \(U_{i}\) and holds whenever \(F_{i}(x)\neq c_{i}\), where \(F_{i}\) is a linear form with support exactly \(U_{i}\).
For \(J\subseteq I\), put
\begin{equation*}
    U(J)=\bigcup_{i\in J}U_{i},\qquad D(J)=2|J|-b(U(J))\text{.}
\end{equation*}

Condition~\eqref{count} says \(D(J)\leq1\) for every nonempty \(J\subseteq I\).
In this form, Lemma~\ref{lists} leads to two useful properties of critical families.

\begin{lemma}\label{minimal}
If \(I\) is a critical family of conditions, then \(D(I)\geq2\) and \(D(I)>D(J)\) for every \(J\subsetneq I\).
Moreover, each \(j\in U(I)\) belongs to at least \(b_{j}+1\) of the sets \(U_{i}\) with \(i\in I\).
\end{lemma}

\begin{proof}
Choose \(M\subseteq I\) maximizing \(D(M)\).
Since \(I\) is infeasible, Lemma~\ref{lists} gives \(D(M)\geq2\).
Fix \(T\subseteq I\setminus M\).
Since \(U(M\cup T)\) is the disjoint union of \(U(M)\) and \(U(T)\setminus U(M)\), we have
\begin{equation}\label{outside}
    \begin{aligned}
        b\bigl(U(T)\setminus U(M)\bigr)
        &=b\bigl(U(M\cup T)\bigr)-b\bigl(U(M)\bigr)\\
        &=\bigl(2|M\cup T|-D(M\cup T)\bigr)-\bigl(2|M|-D(M)\bigr)\\
        &=2|T|+D(M)-D(M\cup T)\\
        &\geq2|T|\text{.}
    \end{aligned}
\end{equation}
Now suppose \(M\neq I\).
Since \(I\) is critical, there is a choice from the lists satisfying all conditions in \(M\).
Fix \(x_{j}=\alpha_{j}\) for each \(j\in U(M)\) according to this choice.
The conditions in \(M\) will remain satisfied regardless of how we choose the remaining variables.

For each \(i\in I\setminus M\), writing \(F_{i}(x)=\sum_{j\in U_{i}}a_{ij}x_{j}\), the inequality \(F_{i}(x)\neq c_{i}\) becomes
\begin{equation*}
    \sum_{j\in U_{i}\setminus U(M)}a_{ij}x_{j}\neq c_{i}-\sum_{j\in U_{i}\cap U(M)}a_{ij}\alpha_{j}\text{.}
\end{equation*}
The right-hand side is now a constant.
For every nonempty \(T\subseteq I\setminus M\), the variables appearing on the left-hand sides of these inequalities for \(i\in T\) are precisely those indexed by \(U(T)\setminus U(M)\).
Thus \eqref{outside} implies \eqref{count}, so Lemma~\ref{lists} lets us choose the remaining variables to satisfy all these inequalities simultaneously.

We have therefore satisfied every condition in \(I\), contradicting its infeasibility.
Hence \(M=I\), and since \(M\) was an arbitrary maximizer of \(D\), the maximizer is unique.

Finally, fix \(j\in U(I)\).
The conditions with \(j\notin U_{i}\) form a proper subfamily of \(I\).
Since \(I\) is critical, we can satisfy these conditions and fix all variables except \(x_{j}\) according to this choice.
Each remaining inequality forbids at most one value in \(A_{j}\).
Since \(I\) is infeasible, these inequalities must forbid all \(|A_{j}|=b_{j}+1\) values.
\end{proof}

\subsection{Weak weightings}\label{sec:weak}

An edge is \bfemph{inclusion-minimal} if it contains no other edge of \(\HH\).
We identify each \(e\in\HH\) with the condition that \(e\) is nonmonochromatic.
Since every edge contains an inclusion-minimal edge, it suffices to check this condition on the inclusion-minimal edges.
We still use all the edges of \(\HH\) to compute the vertex colors.

An edge containing all of \(e\) adds the same weight to every vertex of \(e\).
Thus the only weights that can affect color differences within \(e\) are those indexed by
\begin{equation*}
    \NN(e)=\{f\in\HH:\varnothing\neq f\cap e\subsetneq e\}\text{.}
\end{equation*}
Following Anholcer et al.~\cite[Section~4]{ABG+26}, who used the same idea for hypergraph list coloring, fix a vertex \(u\in e\).
To ensure that \(e\) is nonmonochromatic, it suffices to require that the color of \(u\) differ from the average color on \(e\).
That is, we require \(F_{e}(y)\neq0\), where
\begin{equation*}
    F_{e}(y)=\sum_{v\in e}\bigl(S_{y}(v)-S_{y}(u)\bigr)\text{.}
\end{equation*}
The coefficient of \(y_{f}\) is \(|e\cap f|-|e|\mathbf{1}_{u\in f}\), so the support is exactly \(\NN(e)\).
Thus in Lemma~\ref{minimal} we take \(U_{e}=\NN(e)\).

The next lemma lets us restrict attention to pairwise disjoint edges.
This is useful because each \(f\in\HH\) meets at most \(|f|\) members of a pairwise disjoint family.

\begin{lemma}\label{disjoint}
Suppose every edge list has size at least three.
Then every critical family of inclusion-minimal edges is pairwise disjoint.
\end{lemma}

\begin{proof}
Let \(I\subseteq\HH\) be such a family.
As in the proof of~\cite[Proposition~20]{ABG+26}, let \(M\) consist of the edges of \(I\) disjoint from all the others.
Each \(e\in I\setminus M\) meets some other edge \(e'\in I\).
Since \(e\) is inclusion-minimal, \(e\) cannot contain \(e'\), so \(e\in\NN(e')\subseteq U(I)\).
Also \(e\notin U(M)\), since \(e\) meets no edge of \(M\).
Since \(b_{f}\geq2\),
\begin{equation*}
    b(U(I))\geq b(U(M))+2|I\setminus M|\text{.}
\end{equation*}
Thus \(D(M)\geq D(I)\).
By Lemma~\ref{minimal}, \(I\) is the unique maximizer of \(D\) among its subfamilies.
Hence \(M=I\), so the edges of \(I\) are pairwise disjoint.
\end{proof}

We now use Lemma~\ref{disjoint} to bound the number of choices needed on each edge, even when the edges have different sizes.

\begin{theorem}\label{localweak}
Suppose no edge of \(\HH\) consists entirely of twins.
\begin{enumerate}
\item\label{weakreal} Real lists of size \(|f|+1\) on each edge \(f\) suffice for a weak weighting.
\item\label{weaklocalpos} If every edge has size at least \(s\geq2\), positive real lists of size \(1+\lceil 2|f|/s\rceil\) on each \(f\) suffice.
\end{enumerate}
\end{theorem}

\begin{proof}
If either assertion fails, there is a critical family \(I\subseteq\HH\) of inclusion-minimal edges.
By Lemma~\ref{disjoint}, these edges are pairwise disjoint.
Also \(\NN(e)\neq\varnothing\) for every \(e\in I\), since some two vertices of \(e\) are not twins.

For part~\ref{weakreal}, any \(f\in U(I)\) meets at most \(|f|\) edges of \(I\).
Thus \(y_{f}\) occurs in at most \(|f|=b_{f}\) supports, contradicting Lemma~\ref{minimal}.

For part~\ref{weaklocalpos}, fix \(e\in I\).
Suppose some \(u\in e\) belongs to no edge of \(\NN(e)\).
Then every edge containing \(u\) contains all of \(e\).
Choose \(f\in\NN(e)\) and \(v\in e\cap f\).
The vertex \(v\) receives every weight that \(u\) receives, as well as \(y_{f}\).
By positivity, \(S_{y}(v)>S_{y}(u)\) for every choice of weights.
We could therefore drop the condition on \(e\), contrary to the assumption that \(I\) is critical.

It follows that the edges of \(U(I)\) cover \(\bigcup_{e\in I}e\).
Since the edges in \(I\) are disjoint, we obtain
\begin{equation*}
    b(U(I))\geq\frac{2}{s}\sum_{f\in U(I)}|f|\geq\frac{2}{s}\sum_{e\in I}|e|\geq2|I|\text{,}
\end{equation*}
again contradicting Lemma~\ref{minimal}.
\end{proof}

In an \(r\)-uniform hypergraph, an edge consists entirely of twins precisely when it is isolated.
Taking \(s=r\) in part~\ref{weaklocalpos} gives three choices per edge, proving Theorem~\ref{uniform}(\ref{weakpos}).
For every \(r\geq3\), Bennett et al.~\cite[Theorem~1]{BDFH16} give examples where the common list \(\{1,2\}\) fails.

For arbitrary real lists, a construction of Kalkowski, Karo\'nski and Pfender~\cite{KKP17} shows that the \(r+1\) choices on edges of size \(r\) in part~\ref{weakreal} can be necessary.
In Section~\ref{sec:arbitrary}, we show that \(r\) choices suffice when all edges have size \(r\geq3\).

\subsection{Strong weightings}\label{sec:strong}

For total weightings, Pfender~\cite[proof of Theorem~11]{Pfe13} ensured that each edge was nonmonochromatic by comparing one pair of its vertices.
For strong weightings, we must distinguish every adjacent pair, although it suffices to compare each pair once.
Only the weights of edges that \bfemph{separate} \(u\) and \(v\), meaning they contain exactly one of them, appear in \(S_y(u)-S_y(v)\).

\begin{theorem}\label{localstrong}
Suppose every edge of \(\HH\) has size at most \(r\) and no adjacent vertices are twins.
Orient each adjacent pair \(uv\) and prescribe \(c_{uv}\in\R\).
From any lists of \((r-1)|f|+1\) real numbers on the edges \(f\), we can choose weights such that
\begin{equation*}
    S_{y}(u)-S_{y}(v)\neq c_{uv}\qquad\text{for every oriented pair \(uv\)}\text{.}
\end{equation*}
\end{theorem}

\begin{proof}
Identify each pair \(uv\) with the condition \(S_{y}(u)-S_{y}(v)\neq c_{uv}\).
If the conclusion fails, choose a critical family \(I\) of pairs and let \(U=U(I)\) be the set of edges that separate at least one pair in \(I\).
By Lemma~\ref{minimal}, each \(f\in U\) separates at least \((r-1)|f|+1\) pairs in \(I\).

For each vertex \(v\), let \(A(v)=\{e\in\HH\setminus U:v\in e\}\).
Place two vertices \(u\) and \(v\) in the same class if and only if \(A(u)=A(v)\).
Since no edge outside \(U\) separates a pair in \(I\), both vertices of each such pair lie in the same class.

Let \(Z=\{v:A(v)=\varnothing\}\), the set of vertices whose incident edges all lie in \(U\).
Fix a class \(C\neq Z\) and a vertex \(v\in C\).
Since \(v\notin Z\), we may choose an edge \(e\in A(v)\).
Every \(u\in C\) satisfies \(A(u)=A(v)\), so \(e\) contains \(u\) as well.
Hence \(C\subseteq e\) and \(|C|\leq |e|\leq r\).
It follows that each vertex outside \(Z\) has at most \(r-1\) partners in \(I\).
Thus every \(f\in U\) meets \(Z\), since otherwise it could separate at most \((r-1)|f|\) pairs in \(I\).

Write \(z_{f}=|f\cap Z|\).
Each pair of \(I\) in \(Z\) lies in some edge of \(U\), so there are at most \(\sum_{f\in U}\binom{z_{f}}{2}\) such pairs.
In any other class \(C\), at most one vertex lies in no edge of \(U\), since two such vertices would be adjacent twins.
Writing \(a_{C}\) for the number of vertices of \(C\) covered by \(U\), we have
\begin{equation*}
    2\binom{|C|}{2}=|C|(|C|-1)\leq r a_{C}\text{.}
\end{equation*}
Summing and using \(\sum_{C\neq Z}a_{C}\leq\sum_{f\in U}(|f|-z_{f})\), we obtain
\begin{align*}
    2|I| &\leq \sum_{f\in U}2\binom{z_f}{2} + \sum_{C\neq Z}2\binom{|C|}{2}\\
         &\leq \sum_{f\in U}\bigl[z_{f}(z_{f}-1)+r(|f|-z_{f})\bigr] \\
         &\leq \sum_{f\in U}r(|f|-1)\leq\sum_{f\in U}(r-1)|f|=b(U)\text{,}
\end{align*}
where the last two inequalities follow from \(1\leq z_{f}\leq r\) and \(|f|\leq r\), respectively.
Thus \(D(I)\leq0\), contradicting Lemma~\ref{minimal}.
\end{proof}

For an \(r\)-uniform hypergraph, taking \(c_{uv}=0\) gives \(r^{2}-r+1\) choices per edge, proving Theorem~\ref{uniform}(\ref{stronguni}).
The construction of Bennett et al.~\cite[Theorem~1]{BDFH16} shows that this bound is sharp whenever a projective plane of order \(r-1\) exists.

For graphs, Theorem~\ref{localstrong} also proves the \((1,3)\) case of Wong and Zhu's total weight choosability conjecture~\cite{WZ11}.
Indeed, given vertex weights \(p_{v}\), taking \(c_{uv}=p_{v}-p_{u}\) makes \(v\mapsto p_{v}+S_{y}(v)\) a proper coloring.
Zhu~\cite{Zhu22} proved this for edge lists of size five.

\section{Weak weightings from arbitrary lists}\label{sec:arbitrary}

\subsection{Saving one choice in the uniform case}

Let \(\HH\) be an \(r\)-uniform hypergraph without isolated edges, where \(r\geq3\), and give each edge a list of \(r\) real numbers.
With one fewer choice than in Theorem~\ref{localweak}(\ref{weakreal}), the counting argument leaves open the possibility that each weight involved in a critical family occurs in exactly \(r\) conditions.
We use Hall's theorem to select a monomial and show that this equality prevents cancellation in its coefficient.

\begin{proof}[Proof of the upper bound in Theorem~\ref{signed}]
Suppose there is a critical family \(I\subseteq\HH\) of edges.
As in Section~\ref{sec:weak}, we use the forms \(F_{e}\) comparing the color of a chosen vertex with the average color on \(e\), so \(U_{e}=\NN(e)\).
By Lemma~\ref{minimal}, each \(f\in U(I)\) meets at least \(b_{f}+1=r\) edges of \(I\).
Since the edges of \(I\) are pairwise disjoint by Lemma~\ref{disjoint} and \(|f|=r\), it follows that \(f\) meets exactly \(r\) edges of \(I\), each in a single vertex.

We first select \(m(e)\in\NN(e)\) for each \(e\in I\), using each \(f\in U(I)\) at most \(r-1\) times.
Every \(e\in I\) has a neighbor since no edge is isolated.
Two edges of \(I\) cannot have the same sole neighbor \(f\), since both conditions would then say \(y_{f}\neq0\), contradicting criticality.
Thus for \(T\subseteq I\), at most \(|U(T)|\) edges of \(T\) have just one neighbor.
Counting incidences gives
\begin{equation*}
    2|T|-|U(T)|\leq\sum_{e\in T}|\NN(e)|\leq r|U(T)|\text{.}
\end{equation*}
Hence \(|T|\leq\frac{r+1}{2}|U(T)|\leq(r-1)|U(T)|\).
Taking \(r-1\) copies of each \(f\in U(I)\), Hall's theorem gives the desired selection.

For each \(e\in I\), let \(v_{e}\) be the unique vertex of \(e\cap m(e)\) and choose any other vertex \(u_{e}\in e\).
Put
\begin{equation*}
    P(y)=\prod_{e\in I}\bigl(S_{y}(v_{e})-S_{y}(u_{e})\bigr),\qquad
    M=\prod_{e\in I}y_{m(e)}\text{.}
\end{equation*}
Choosing \(y_{m(e)}\) from the factor at each \(e\) contributes \(+1\) to the coefficient of \(M\) in \(P\).
Suppose some other way of obtaining \(M\) uses a negative term \(-y_{f}\) at an edge \(e\).
Then \(f\) meets \(e\) only at \(u_{e}\), whereas \(m(e)\) meets \(e\) only at \(v_{e}\).

Since \(r\geq3\), choose a third vertex \(w\in e\setminus\{u_{e},v_{e}\}\).
In \(I\), strengthen only the condition on \(e\) by requiring \(S_{y}(v_{e})\neq S_{y}(w)\).
This keeps \(y_{m(e)}\) in the condition on \(e\) and removes \(y_{f}\).
The strengthened family is still infeasible, so it contains a critical subfamily \(J\).
We have \(e\in J\), since \(I\setminus\{e\}\) is feasible.

Each variable in \(I\) either retains all \(r\) of its occurrences in \(J\) or disappears entirely.
Indeed, the change at \(e\) can only remove occurrences, and by Lemma~\ref{minimal} every variable in \(J\) must occur there at least \(r\) times.
In particular, \(y_{f}\) is absent from \(J\), since it lost its occurrence at \(e\).
Every variable that remains occurs only in conditions indexed by \(J\), so only the corresponding factors of \(P\) can supply it.

Now consider the part of \(M\) originally supplied by the factors indexed by \(J\),
\begin{equation*}
    \prod_{a\in J}y_{m(a)}\text{.}
\end{equation*}
Every variable in this product occurs in \(J\), including \(y_{m(e)}\).
To obtain \(M\), we must therefore take all \(|J|\) variables in this product, counted with multiplicity, from the \(|J|\) factors indexed by \(J\).
Choosing \(-y_{f}\) at \(e\) would leave only \(|J|-1\) factors to supply them.

Hence every contribution to the coefficient of \(M\) is \(+1\).
Every exponent in \(M\) is at most \(r-1\), so the Combinatorial Nullstellensatz gives a choice from the lists with \(P(y)\neq0\).
This makes every edge of \(I\) nonmonochromatic, a contradiction.
\end{proof}

The upper bound in Theorem~\ref{signed} extends to complex lists by projection onto a line.
Choose \(t\in\R\) so that \(z\mapsto\Re z+t\Im z\) is injective on each list, avoiding finitely many values of \(t\).
A weak weighting from the projected lists lifts to one from the original lists, since equal sums have equal projections.

\subsection{Lower bounds}

For \(r=3\) the upper bound is sharp by the examples of Bennett et al.~\cite[Theorem~1]{BDFH16}.
For \(r\geq4\), both lower bounds use the same construction.

Start with edges \(B_{i}\) of weights \(x_{i}\) and a family of nonempty index sets \(T\).
For each \(T\), create a vertex \(p_{T}\) belonging to \(B_{i}\) exactly when \(i\in T\).
Add an edge \(E_{T}\) consisting of \(p_{T}\) and \(r-1\) new private vertices.
Complete each \(B_{i}\) to size \(r\) with private vertices, taking \(r\) at least the maximum number of sets containing any one index.
The private vertices of \(E_{T}\) have color \(y_{E_{T}}\), while \(p_{T}\) has color \(y_{E_{T}}+\sum_{i\in T}x_{i}\).
A weak weighting therefore requires
\begin{equation}\label{subsetsums}
    \sum_{i\in T}x_{i}\neq0\qquad\text{for every \(T\)}\text{.}
\end{equation}

\begin{proof}[Proof of the lower bounds in Theorem~\ref{signed} for \(r\geq4\)]
For the counterexample with three choices, take four edges \(B_{1},\ldots,B_{4}\) and the nine sets
\begin{equation*}
    \{1\},\ \{2\},\ \{3\},\ \{4\},\quad
    \{1,2\},\ \{2,3\},\ \{3,4\},\quad
    \{1,3,4\},\ \{1,2,4\}\text{.}
\end{equation*}
Each index occurs four times, so the construction works for every \(r\geq4\).
The resulting hypergraph is simple and has \(13\) edges, none isolated.
For \(r=4\) it has \(36\) vertices.

Give \(B_{i}\) the list \(\{0,1,2\}\) for odd \(i\) and \(\{0,-1,-2\}\) for even \(i\).
Give each \(E_{T}\) any three-element list.
In \eqref{subsetsums} the singletons exclude zero, and the pairs force \((x_{1},x_{2},x_{3},x_{4})=(a,-b,a,-b)\) with \(\{a,b\}=\{1,2\}\).
One of the two triple sums \(2a-b\) and \(a-2b\) is then zero, contradicting \eqref{subsetsums}.
Thus three choices can fail for every \(r\geq4\), and the upper bound is sharp for \(r=4\).

\medskip
For the asymptotic lower bound, fix \(k\geq2\) and take \(n=4k\).
Let \(\mathcal{T}\) consist of all unions of a nonempty interval in \(\{1,\ldots,2k\}\) and a nonempty interval in \(\{2k+1,\ldots,4k\}\).

Each half of the index set contains \(\binom{2k+1}{2}=k(2k+1)\) nonempty intervals.
Of these, exactly \(j(2k-j+1)\leq k(k+1)\) contain the \(j\)th index of that half, by counting choices of the two endpoints.
Pairing each such interval with any interval in the other half, we see that each index occurs in at most \(k^{2}(k+1)(2k+1)\) sets.
Thus the construction works for every \(r\geq k^{2}(k+1)(2k+1)\).
The sets consisting of one index from each half distinguish all the \(B_{i}\), and there are no isolated edges.

Give \(B_{i}\) the list \(\{1,\ldots,k\}\) for \(i\leq2k\) and \(\{-1,\ldots,-k\}\) for \(i>2k\).
Give each \(E_{T}\) the list \(\{1,\ldots,k\}\).

We show that every choice of weights violates \eqref{subsetsums}.
For \(0\leq i,j\leq2k\), consider the sums
\begin{equation*}
    P_{i,j}=\sum_{\ell=1}^{i}x_{\ell}+\sum_{\ell=1}^{j}x_{2k+\ell}\text{.}
\end{equation*}
These are integers in \([-2k^{2},2k^{2}]\).
Since \((2k+1)^{2}>4k^{2}+1\), two of them coincide.
Moreover, \(P_{i,j}\) is strictly increasing in \(i\) and strictly decreasing in \(j\), so after relabeling we have \(P_{i,j}=P_{i',j'}\) with \(i<i'\) and \(j<j'\).
Subtracting gives
\begin{equation*}
    \sum_{\ell=i+1}^{i'}x_{\ell}+\sum_{\ell=j+1}^{j'}x_{2k+\ell}=0\text{.}
\end{equation*}
The set \(T=\{i+1,\ldots,i'\}\cup\{2k+j+1,\ldots,2k+j'\}\) belongs to \(\mathcal{T}\), contradicting \eqref{subsetsums}.

For each sufficiently large \(r\), take the largest \(k\) with \(k^{2}(k+1)(2k+1)\leq r\).
Then \(k=\Theta(r^{1/4})\), and we have exhibited lists of size \(k\) that exclude zero and admit no weak weighting.
\end{proof}

\section*{Tool and computational resource disclosure}
\pdfbookmark[1]{Tool and computational resource disclosure}{disclosure}

The proofs in this paper were assisted by GPT-6.3 Astra.
We subsequently reviewed and refined the ideas, wrote them as shown above, and take full responsibility for the content of this paper.


\begingroup
\small
\begin{thebibliography}{BDFH16}
\pdfbookmark[1]{References}{references}
\setlength{\itemsep}{4pt}
\raggedright
\setlength{\parskip}{0pt}

\bibitem[AGMZ13]{AGMZ13}
S.~Akbari, M.~Ghanbari, R.~Manaviyat, and S.~Zare.
\newblock \href{https://doi.org/10.1007/s00373-011-1112-4}{On the lucky choice number of graphs}.
\newblock \emph{Graphs and Combinatorics}, 29(2):157--163, 2013.

\bibitem[Alo99]{Alo99}
N.~Alon.
\newblock \href{https://doi.org/10.1017/S0963548398003411}{Combinatorial Nullstellensatz}.
\newblock \emph{Combinatorics, Probability and Computing}, 8(1--2):7--29, 1999.

\bibitem[ABG19]{ABG19}
M.~Anholcer, B.~Bosek, and J.~Grytczuk.
\newblock \href{https://doi.org/10.26493/1855-3974.1317.745}{Weight choosability of oriented hypergraphs}.
\newblock \emph{Ars Mathematica Contemporanea}, 16:111--117, 2019.

\bibitem[ABG\textsuperscript{+}26]{ABG+26}
M.~Anholcer, B.~Bosek, G.~Gutowski, M.~Laso\'n, J.~Przyby\l o, O.~Serra, M.~Tuczy\'nski, L.~Vena, and M.~Zaj\k{a}c.
\newblock \href{https://doi.org/10.37236/15173}{Alon--Tarsi for hypergraphs}.
\newblock \emph{The Electronic Journal of Combinatorics}, 33(3):Paper No.~P3.74, 2026.

\bibitem[BBC\textsuperscript{+}14]{BBC14}
T.~Bartnicki, B.~Bosek, S.~Czerwi\'nski, J.~Grytczuk, G.~Matecki, and W.~\.Zelazny.
\newblock \href{https://doi.org/10.1007/s00373-013-1331-y}{Additive coloring of planar graphs}.
\newblock \emph{Graphs and Combinatorics}, 30(5):1087--1098, 2014.

\bibitem[BGN09]{BGN09}
T.~Bartnicki, J.~Grytczuk, and S.~Niwczyk.
\newblock \href{https://doi.org/10.1002/jgt.20354}{Weight choosability of graphs}.
\newblock \emph{Journal of Graph Theory}, 60(3):242--256, 2009.

\bibitem[BDFH16]{BDFH16}
P.~Bennett, A.~Dudek, A.~Frieze, and L.~Helenius.
\newblock \href{https://doi.org/10.37236/5709}{Weak and strong versions of the 1-2-3 conjecture for uniform hypergraphs}.
\newblock \emph{The Electronic Journal of Combinatorics}, 23(2):Paper No.~P2.46, 2016.

\bibitem[CGZ09]{CGZ09}
S.~Czerwi\'{n}ski, J.~Grytczuk, and W.~\.{Z}elazny.
\newblock \href{https://doi.org/10.1016/j.ipl.2009.05.011}{Lucky labelings of graphs}.
\newblock \emph{Information Processing Letters}, 109(18):1078--1081, 2009.

\bibitem[KKP17]{KKP17}
M.~Kalkowski, M.~Karo\'nski, and F.~Pfender.
\newblock \href{https://doi.org/10.1002/jgt.22100}{The 1-2-3-conjecture for hypergraphs}.
\newblock \emph{Journal of Graph Theory}, 85:706--715, 2017.

\bibitem[KLT04]{KLT04}
M.~Karo\'nski, T.~\L uczak, and A.~Thomason.
\newblock \href{https://doi.org/10.1016/j.jctb.2003.12.001}{Edge weights and vertex colours}.
\newblock \emph{Journal of Combinatorial Theory, Series B}, 91(1):151--157, 2004.

\bibitem[Keu24]{Keu24}
R.~Keusch.
\newblock \href{https://doi.org/10.1016/j.jctb.2024.01.002}{A solution to the 1-2-3 conjecture}.
\newblock \emph{Journal of Combinatorial Theory, Series B}, 166:183--202, 2024.

\bibitem[KK26]{KK26}
A.~Koutsoutis and J.~Koutsoutis.
\newblock An elementary proof of a tight \(\Delta+1\) bound for the additive chromatic number.
\newblock \href{https://arxiv.org/abs/2610.30174}{arXiv:2610.30174}, 2026.

\bibitem[Pfe13]{Pfe13}
F.~Pfender.
\newblock Total weight choosability in hypergraphs.
\newblock \href{https://arxiv.org/abs/1312.6329}{arXiv:1312.6329}, 2013.

\bibitem[Sax13]{Sax13}
D.~Saxton.
\newblock \href{https://doi.org/10.1016/j.jcta.2013.02.002}{Essential positive covers of the cube}.
\newblock \emph{Journal of Combinatorial Theory, Series A}, 120(5):971--975, 2013.

\bibitem[WZ11]{WZ11}
T.-L.~Wong and X.~Zhu.
\newblock \href{https://doi.org/10.1002/jgt.20500}{Total weight choosability of graphs}.
\newblock \emph{Journal of Graph Theory}, 66(3):\allowbreak 198--212, 2011.

\bibitem[WY26]{WY26}
H.~Wu and N.~Yang.
\newblock Proof of the weighted permanent conjecture.
\newblock \href{https://arxiv.org/abs/2612.29378}{arXiv:2612.29378}, 2026.

\bibitem[Yu26]{Yu26}
Y.~Yu.
\newblock The permanent rank of a matrix (part two).
\newblock \emph{Preprints.org}, \href{https://www.preprints.org/manuscript/202603.0035/v1}{202603.0035}, 2026.

\bibitem[Zhu22]{Zhu22}
X.~Zhu.
\newblock \href{https://doi.org/10.1016/j.jctb.2022.08.006}{Every nice graph is \((1,5)\)-choosable}.
\newblock \emph{Journal of Combinatorial Theory, Series B}, 157:524--551, 2022.

\end{thebibliography}
\endgroup
\end{document}